\documentclass[11pt,leqno]{article}

\usepackage{amsfonts,latexsym,amsmath,amssymb,amsthm}
\usepackage{fullpage}
\usepackage{hyperref}
\usepackage{setspace}
\usepackage{dsfont}

\newtheorem{theorem}{Theorem}[section]
\newtheorem{lemma}[theorem]{Lemma}
\newtheorem{proposition}[theorem]{Proposition}
\newtheorem{corollary}[theorem]{Corollary}

\newtheorem{remark}[theorem]{Remark}
\theoremstyle{definition}

\theoremstyle{remark}

\numberwithin{equation}{section}

\renewcommand{\leq}{\leqslant}
\renewcommand{\geq}{\geqslant}

\newcommand{\conv}{\operatorname{conv}}
\newcommand{\aff}{\operatorname{aff}}
\newcommand{\spn}{\operatorname{span}}
\newcommand{\inter}{\operatorname{int}}
\newcommand{\supp}{\operatorname{supp}}
\newcommand{\rec}{\operatorname{rec}}
\newcommand{\Flt}{\operatorname{Flt}}
\newcommand{\vol}{\operatorname{vol}}

\hypersetup{colorlinks=true,linkcolor=blue,citecolor=blue,urlcolor=blue}

\begin{document}
\small

\title{\bf Discrete log-concavity: Integrability, half-space depth, and random polytopes}
\author{Minas Pafis}
\date{}
\maketitle

\begin{abstract}\footnotesize
We study discrete log-concave functions and probability measures on $\mathbb{Z}^n$. We prove that the log-concave extension of every summable discrete log-concave function on $\mathbb{Z}^n$ is integrable on $\mathbb{R}^n$, settling a previously open question. For $n\geq2$, the integral of the log-concave extension
of a discrete log-concave probability mass function can be arbitrarily large, whereas it is bounded from above
by $2^n$ in the symmetric case. We also establish the sharp estimate $$\mu(\{x:q_\mu(x)\leq\varepsilon\})\leq D_n\varepsilon^{2/(n+1)}, \quad 0<\varepsilon<1$$ for the half-space depth $q_\mu$ of any discrete log-concave probability measure $\mu$ on $\mathbb{Z}^n$, where $D_n>0$ depends only on the dimension. The exponent $2/(n+1)$ coincides with the optimal exponent in the corresponding estimates for the wet part in the continuous log-concave case. We further show that the Cram\'er transform $\Lambda_\mu^\ast$ satisfies $\mathbb{E}_\mu[e^{t\Lambda_\mu^\ast}]<+\infty$ for every $0<t<1$, and that this range of exponents is optimal. Moreover, for $t>0$, the corresponding expectation is uniformly bounded over this class of measures if and only if $t<2/(n+1)$. Finally, as an application of the half-space depth estimate, we obtain upper bounds of order $N^{-2/(n+1)}$ and $N^{(n-1)/(n+1)}$ for the expected missing measure and the expected number of vertices, respectively, of random polytopes generated by $N$ independent samples from a discrete log-concave probability measure on $\mathbb{Z}^n$. Both exponents are optimal uniformly over this class of measures.
\end{abstract} 

%%%%%%%%%%%%%%%%%%%%%%%%%%%%%%%%%%%%%%%%%%%%%%%%%%%%%%%%%%%%%%%%%%%%%%%%%%%%%%%%%%%%%%%%%%%%%%%%%%%%%%%%%%%%%%%%%%%%%%%%%%%%%%%%%%%%%%%%%%%%%%%%%%
\section{Introduction}\label{sec:intro}
%%%%%%%%%%%%%%%%%%%%%%%%%%%%%%%%%%%%%%%%%%%%%%%%%%%%%%%%%%%%%%%%%%%%%%%%%%%%%%%%%%%%%%%%%%%%%%%%%%%%%%%%%%%%%%%%%%%%%%%%%%%%%%%%%%%%%%%%%%%%%%%%%%

A natural question in the study of discrete log-concavity is to what 
extent properties of log-concave functions and measures on $\mathbb{R}^n$ 
remain valid in the discrete setting. Recall that a non-negative function 
$f$ on $\mathbb{R}^n$ is called log-concave if
$$f((1-\lambda)x+\lambda y)\geq f(x)^{1-\lambda}f(y)^\lambda$$
for every $x,y\in\mathbb{R}^n$ and $\lambda\in(0,1)$. A probability measure 
on $\mathbb{R}^n$ is called log-concave if it admits a log-concave 
density with respect to Lebesgue measure. By the Pr\'ekopa--Leindler inequality, log-concavity is 
preserved under convolution and marginalization. Another basic 
property of log-concave functions, which is of particular interest 
to us, is that every integrable log-concave function $f$ on 
$\mathbb{R}^n$ with full-dimensional support satisfies
$$f(x)\leq Ae^{-B\|x\|_2},\quad x\in\mathbb{R}^n,$$
for some constants $A,B>0$.

In the discrete setting, log-concavity in one dimension has been extensively studied, particularly in connection with unimodality and the study of combinatorial sequences (see \cite{Brenti1989,Stanley1989}). A non-negative sequence $(p(k))_{k\in\mathbb{Z}}$ with interval support is discrete log-concave if
$$p(k)^2\geq p(k-1)p(k+1)$$
for every $k\in\mathbb{Z}$. As in the continuous setting, log-concavity on $\mathbb{Z}$ is preserved under convolution (see Hoggar \cite{Hoggar1974}). For a survey of log-concavity in both the continuous and the discrete settings, we refer to \cite{SaumardWellner2014}.

Several results concerning log-concave probability measures on $\mathbb{R}$ have their analogues for discrete log-concave probability measures on $\mathbb{Z}$. For instance, Bobkov, Marsiglietti and Melbourne \cite{BMM2022} obtained bounds for concentration functions and R\'enyi entropies of discrete log-concave distributions in terms of their variance. Jakimiuk, Murawski, Nayar and S\l{}obodianiuk \cite{JMNS2024} developed a discrete analogue of the method of degrees of freedom of a log-concave function and used it to establish a sharp inequality relating the maximal mass of a discrete log-concave probability measure to its variance.

There has also been considerable interest in discrete analogues of the fundamental inequalities of convex geometry. Klartag and Lehec \cite{KlartagLehec2019} established a discrete version of the Pr\'ekopa--Leindler inequality on $\mathbb{Z}$, in the course of their study of Laplace transforms of log-concave measures on the half-line. Transport proofs of discrete Pr\'ekopa--Leindler type inequalities were given by Gozlan, Roberto, Samson and Tetali \cite{GRST2021}, while Halikias, Klartag and Slomka \cite{HKS2021} gave an alternative proof and further extensions. We also refer to \cite{IYZ2020} for geometric and functional versions of the Brunn--Minkowski inequality involving the lattice point enumerator.

In higher dimensions, however, there are several ways to define discrete log-concavity, and properties that are valid in the continuous or the one-dimensional discrete setting need not remain valid on $\mathbb{Z}^n$. We refer to \cite{Mur} for a systematic study of discrete convexity. One of the notions of discrete log-concavity on $\mathbb{Z}^n$ is based on convex extensibility. It was used by Fradelizi, Gavalakis and Rapaport \cite{FGR2026} in their study of the asymptotic monotonicity of entropy for sums of independent and identically distributed log-concave random vectors on $\mathbb{Z}^n$ under suitable isotropicity assumptions. In this work we adopt the notion of discrete log-concavity based on convex extensibility, as formulated by Brazitikos and the author \cite{BP-discrete} in order to study threshold phenomena for the expected measure of random polytopes generated by discrete log-concave probability measures on $\mathbb{Z}^n$.

For a function $g:\mathbb{Z}^n\to\mathbb{R}\cup\{+\infty\}$ which is not identically equal to $+\infty$, define $\widetilde g:\mathbb{R}^n\to\mathbb{R}\cup\{\pm\infty\}$ by
\begin{equation}\label{eq:convex-extension-definition}
\widetilde g(x)=\sup\{a(x) \mid a:\mathbb{R}^n\to\mathbb{R}\text{ is affine and }a(k)\leq g(k)\text{ for every }k\in\mathbb{Z}^n\}.
\end{equation}
Note that $\widetilde g$ is a convex function. Following \cite{Mur}, we say that $g$ is \textit{convex extensible} if $\widetilde g(k)=g(k)$ for every $k\in\mathbb{Z}^n$. A set in $\mathbb{R}^n$ is called full-dimensional if its affine hull is $\mathbb{R}^n$. A function $p:\mathbb{Z}^n\to[0,+\infty)$ is called \textit{discrete log-concave} if its support
$$\supp(p)=\{k\in\mathbb{Z}^n:p(k)>0\}$$
is full-dimensional and $g=-\log p$ is convex extensible, with the convention $-\log 0=+\infty$. We denote by $f=e^{-\widetilde g}$ the log-concave extension of $p$ on $\mathbb{R}^n$. A probability measure on $\mathbb{Z}^n$ is called \textit{discrete log-concave} if its probability mass function is discrete log-concave. In dimension one, this definition agrees with the usual definition of a log-concave sequence (see \cite[Proposition~3.5]{BP-discrete}).  However, in dimensions $n\geq2$, 
discrete log-concavity is not, in general, preserved under 
convolution (see \cite[Example~3.15]{Mur}) or marginalization.

\medskip

\noindent\textbf{Main results.}
It is natural to ask whether summability of a discrete log-concave function $p$ on $\mathbb{Z}^n$ implies integrability of its log-concave extension on $\mathbb{R}^n$. This question was raised in \cite{BP-discrete}, where an affirmative answer was given in dimensions one and two, as well as under some additional assumptions in higher dimensions. The first result of this work answers the question in full generality.

\begin{theorem}\label{thm:extension-integrability}
Let $p:\mathbb{Z}^n\to[0,+\infty)$ be a discrete log-concave function with $\sum_{k\in\mathbb{Z}^n}p(k)<+\infty$. Then its log-concave extension $f$ satisfies
$$\int_{\mathbb{R}^n}f(x)\,dx<+\infty.$$
In particular, there exist constants $A,B>0$ such that
$$p(k)\leq Ae^{-B\|k\|_2},\quad k\in\mathbb{Z}^n.$$
\end{theorem}

The main idea of the proof is to show that the failure of integrability forces the existence of an irrational recession direction of the convex extension. By studying the projection of the integer lattice onto the orthogonal complement of this direction and applying the flatness theorem, we deduce that the support of the original function is contained in finitely many parallel rational hyperplanes. An induction on the dimension then yields the desired linear lower bound for the convex extension. 

In contrast to the one-dimensional case, for $n \geq 2$ the integral of the log-concave extension of a discrete log-concave probability mass function cannot be bounded from above by a constant depending on the dimension. Nevertheless, if the probability mass function is even, then this integral is bounded from above by $2^n$ (see Subsection~\ref{subsec:extension-integral}).

We next turn to the study of the half-space depth of discrete log-concave probability measures. Given a Borel probability measure $\mu$ on $\mathbb{R}^n$, Tukey's half-space depth of $x\in\mathbb{R}^n$ is defined by
$$q_\mu(x)=\inf\{\mu(H): H\text{ is a closed half-space containing }x\}.$$
We refer the reader to the survey article of Nagy, Sch\"{u}tt and Werner
\cite{Nagy-Schutt-Werner-2019} for an extensive and comprehensive survey on Tukey's half-space depth, with an emphasis on its connections
with convex geometry, and many references. 

The half-space depth appears naturally in the study of random polytopes. In particular, the quantity
$$\mu(\{x:q_\mu(x)\leq\varepsilon\})$$
is the measure of the wet part at level $\varepsilon$.  In the case where $\mu$ is the uniform probability measure on a convex body, the classical estimates of B\'ar\'any and Larman \cite{BaranyLarman1988} give an upper bound of order $\varepsilon^{2/(n+1)}$, with a constant depending only on the dimension. The same estimate holds for general log-concave probability measures on $\mathbb{R}^n$ (see \cite[Theorem~5.3]{PafisCapCoverings2026}). Our next result establishes the discrete analogue of this estimate, with the same optimal exponent.

\begin{theorem}\label{thm:depth-upper-bound}
Let $n\geq1$. There exists a constant $D_n\geq1$, depending only on $n$, such that for every discrete log-concave probability measure $\mu$ on $\mathbb{Z}^n$ and every $0<\varepsilon<1$,
\begin{equation}\label{eq:depth-main}
\mu(\{x:q_\mu(x)\leq\varepsilon\})\leq D_n\varepsilon^{\frac{2}{n+1}}.
\end{equation}
The exponent $2/(n+1)$ cannot be increased uniformly over the class of discrete log-concave probability measures on $\mathbb{Z}^n$.
\end{theorem}

Theorem~\ref{thm:depth-upper-bound} is proved independently of Theorem~\ref{thm:extension-integrability}. We first establish the estimate for uniform probability measures on finite sets of lattice points of convex sets, using an upper bound for the number of vertices of a lattice polytope in terms of the number of its lattice points, and then pass to general discrete log-concave measures by considering the superlevel sets of their probability mass functions.

We next study the exponential integrability of the Cram\'er transform. For a Borel probability measure $\mu$ on $\mathbb{R}^n$, its logarithmic moment generating function is defined by
$$\Lambda_\mu(\xi)=\log\int_{\mathbb{R}^n}e^{\langle\xi,y\rangle}\,d\mu(y),\quad \xi\in\mathbb{R}^n,$$
and its Cram\'er transform by
$$\Lambda_\mu^\ast(x)=\sup_{\xi\in\mathbb{R}^n}\{\langle\xi,x\rangle-\Lambda_\mu(\xi)\},\quad x\in\mathbb{R}^n.$$
Note that $\Lambda_\mu^\ast\geq 0$, as can be seen by taking $\xi=0$ in its definition and observing that $\Lambda_\mu(0)=0$. 

The relation between the Cram\'er transform and the half-space depth has been used in the study of threshold phenomena for the expected measure of random polytopes, both in the continuous and the discrete setting (see \cite{BP-discrete} and the references therein). In particular, for every Borel probability measure $\mu$ on $\mathbb{R}^n$ we have
$$q_\mu(x)\leq e^{-\Lambda_\mu^\ast(x)},\quad x\in\mathbb{R}^n,$$
which follows directly from Markov's inequality. We obtain the following two consequences of our main results.

\begin{theorem}\label{thm:cramer-exponential}
Let $n\geq1$.
\begin{enumerate}
\item[{\rm (i)}] For every discrete log-concave probability measure $\mu$ on $\mathbb{Z}^n$ and every $0<t<1$,
$$\mathbb{E}_\mu\big[e^{t\Lambda_\mu^\ast}\big]<+\infty.$$
The range of positive exponents $t$ is optimal.
\item[{\rm (ii)}] For every $t>0$,
$$\sup_\mu\mathbb{E}_\mu\big[e^{t\Lambda_\mu^\ast}\big]<+\infty\quad\Longleftrightarrow\quad t<\frac{2}{n+1},$$
where the supremum is taken over all discrete log-concave probability measures on $\mathbb{Z}^n$. More precisely, for $0<t<2/(n+1)$,
$$\mathbb{E}_\mu\big[e^{t\Lambda_\mu^\ast}\big]\leq 1+\frac{D_nt}{2/(n+1)-t},$$
where $D_n$ is the constant in Theorem~$\ref{thm:depth-upper-bound}$.
\end{enumerate}
\end{theorem}

Part (i) of Theorem~\ref{thm:cramer-exponential} is a consequence of Theorem~\ref{thm:extension-integrability} and strengthens \cite[Theorem~2.1]{BP-discrete}, where finiteness of all moments of the Cram\'er transform was established under the assumption that the log-concave extension of the probability mass function is integrable. Part (ii) follows from Theorem~\ref{thm:depth-upper-bound}. Notice that the optimal range of exponents for individual exponential integrability is strictly larger than the one for uniform exponential integrability when $n\geq2$.

Finally, as a further application of Theorem~\ref{thm:depth-upper-bound}, we study random polytopes generated by discrete log-concave probability measures. Let $\mu$ be a discrete log-concave probability measure on $\mathbb{Z}^n$ and $X_1,\ldots,X_N$ be independent random vectors with distribution $\mu$. Set $P_N=\conv\{X_1,\ldots,X_N\}$ and let $f_0(P_N)$ be the number of vertices of $P_N$. We give sharp upper bounds for the expected missing measure and the expected number of vertices of $P_N$.
\begin{theorem}\label{thm:random-polytopes}
    Let $n \geq 1$. There exist constants $A_n,B_n>0$, depending only on $n$, such that for every discrete log-concave probability measure $\mu$ on $\mathbb{Z}^n$ and every $N\geq1$,
$$\mathbb{E}\big[1-\mu(P_N)\big]\leq A_nN^{-\frac{2}{n+1}},\qquad
\mathbb{E}\big[f_0(P_N)\big]\leq B_nN^{\frac{n-1}{n+1}}.$$
Both exponents are optimal uniformly over the class of discrete log-concave probability measures on $\mathbb{Z}^n$.
\end{theorem}  
The proof of Theorem~\ref{thm:random-polytopes} combines
Theorem~\ref{thm:depth-upper-bound} with an upper bound
for the expected missing measure in terms of the Laplace
transform of the half-space depth, established in
\cite{Pafis-random}. To estimate the expected number of
vertices, we use the observation that every vertex of
$P_N$, when it first appears in the sample, lies outside
the convex hull of the preceding points.

The paper is organized as follows. In Section~\ref{sec:preliminaries} we introduce some notation and gather the necessary preliminary results. Section~\ref{sec:tools} contains auxiliary results from convex analysis and the geometry of numbers, which are used in Section~\ref{sec:integrability} to prove Theorem~\ref{thm:extension-integrability}. In Section~\ref{sec:probability-measures} we prove Theorems~\ref{thm:depth-upper-bound} and \ref{thm:cramer-exponential}. Finally, in Section~\ref{sec:random-polytopes} we prove Theorem~\ref{thm:random-polytopes}.

%%%%%%%%%%%%%%%%%%%%%%%%%%%%%%%%%%%%%%%%%%%%%%%%%%%%%%%%%%%%%%%%%%%%%%%%%%%%%%%%%%%%%%%%%%%%%%%%%%%%%%%%%%%%%%%%%%%%%%%%%%%%%%%%%%%%%%
\section{Preliminaries and auxiliary results}\label{sec:preliminaries}
%%%%%%%%%%%%%%%%%%%%%%%%%%%%%%%%%%%%%%%%%%%%%%%%%%%%%%%%%%%%%%%%%%%%%%%%%%%%%%%%%%%%%%%%%%%%%%%%%%%%%%%%%%%%%%%%%%%%%%%%%%%%%%%%%%%%%%

We work in ${\mathbb R}^n$, which is equipped with the standard inner product $\langle\cdot ,\cdot\rangle $. We denote the corresponding Euclidean norm by $\|\cdot\|_2$ and the volume in $\mathbb{R}^n$ by $\vol_n$. For $a,b>0$ we write $a\approx_n b$ if there exist constants $C_n,c_n>0$, depending only on $n$, such that $c_nb\leq a \leq C_n b$. We use the notation $B(x,r)$ and $\overline B(x,r)$ for the open and closed Euclidean balls, respectively, centered at $x$, with radius $r>0$, while $S^{n-1}$ is the Euclidean unit sphere in $\mathbb{R}^n$.
 
For a set $A \subseteq \mathbb{R}^n$ we denote by $\conv(A)$ and $\aff(A)$ its convex and affine hull, respectively, while $\overline{A}$ is its closure. Its indicator function is $\mathbf{1}_A$. If $A$ is finite, we denote its cardinality by $|A|$. We say that $A$ is full-dimensional if $\aff(A)=\mathbb{R}^n$. 

A vector $u\in S^{n-1}$ is called \textit{rational} if $\mathbb{R} u\cap\mathbb{Z}^n\neq\{0\}$ and \textit{irrational} otherwise. If $F$ is a $d$-dimensional subspace of $\mathbb{R}^n$ we write $P_F$ for the orthogonal projection from $\mathbb{R}^n$ onto $F$, and set $$B_F(x,r)=B(x,r) \cap F, \quad \overline B_F(x,r)= \overline B(x,r) \cap F.$$
The subspace $F$ will be called \textit{rational} if it is spanned by vectors of $\mathbb{Z}^n$. If $F$ is rational, there exist integer vectors $v_1,\ldots,v_d$  forming a basis of $F$ and satisfying $$F \cap \mathbb{Z}^n=\mathbb{Z}v_1+\cdots+\mathbb{Z}v_d.$$

A convex body in $\mathbb{R}^n$ is a compact and convex subset $K$ of $\mathbb{R}^n$ with non-empty interior. If $K \subseteq \mathbb{R}^n$ is  convex, we define its recession cone as $$\rec(K)=\{ u \in \mathbb{R}^n: x+tu \in K \ \text{ for every  } x \in K \text{ and } t \geq 0 \}.$$ Observe that $0 \in \rec(K)$ for every convex set $K$. The following result is from \cite[Theorem 8.4]{Rockafellar-book}.

\begin{theorem}\label{thm:rec-cone-non-trivial}
Let $K$ be a non-empty, closed and convex subset of $\mathbb{R}^n$. Then $K$ is bounded if and only if $\rec(K) = \{0\}$.
\end{theorem}

A convex set $K$ will be called symmetric if $K=-K$. A discrete log-concave probability measure on $\mathbb{Z}^n$ is symmetric if its probability mass function is even.

A subset $\Gamma$ of $\mathbb{R}^n$ is an additive subgroup if $0 \in \Gamma$ and for every $x,y \in \Gamma$ we have that $x-y \in \Gamma$. An additive subgroup $\Gamma$ of $\mathbb{R}^n$ will be called \textit{discrete} if there exists $\varepsilon>0$ such that $B(0,\varepsilon) \cap \Gamma=\{0\}$. In other words, if the origin is isolated in $\Gamma$. Observe that since $\Gamma$ is a subgroup, this implies that every vector of $\Gamma$ is isolated. A \textit{lattice} in $\mathbb{R}^n$ is a discrete additive subgroup that spans $\mathbb{R}^n$. Equivalently, $L \subseteq \mathbb{R}^n$ is a lattice if there exist $n$ linearly independent vectors $v_1,\ldots,v_n \in \mathbb{R}^n$ such that $$L=\mathbb{Z}v_1+\cdots+\mathbb{Z}v_n.$$ We then say that the vectors $v_1,\ldots,v_n$ form a basis of the lattice. For a lattice $L \subseteq \mathbb{R}^n$ we define its dual by $$L^\ast=\{x: \langle x,y \rangle \in \mathbb{Z}\ \text{ for every } y \in L\},$$ which is also a lattice in $\mathbb{R}^n$.

We shall also use the classical structure theorem for closed additive subgroups of Euclidean space (see \cite[Theorem~9.11]{Hewitt-Ross-1963}).

\begin{theorem}\label{thm:group-structural}
Let $G$ be a closed and non-trivial additive subgroup of $\mathbb{R}^n$. There are linearly independent vectors
$v_1,\ldots,v_q\in\mathbb{R}^n$ and an integer $p$ with $0\leq p\leq q\leq n$ such that
$$G=\mathbb{R}v_1+\cdots+\mathbb{R}v_p+\mathbb{Z}v_{p+1}+\cdots+\mathbb{Z}v_q.$$
\end{theorem}

For a function $g:\mathbb{Z}^n\to\mathbb{R}\cup\{+\infty\}$ which is not identically equal to $+\infty$, recall the definition of $\widetilde{g}$ from \eqref{eq:convex-extension-definition}. We can also write 
\begin{equation}\label{eq:alternative-representation}\widetilde{g}(x) =\sup \{ c(x) \mid \ c: \mathbb{R}^n \to \mathbb{R} \cup \{+\infty\} \text{ is convex, lsc and } c(k)\leq g(k) \text{ for every } k \in \mathbb{Z}^n \},
\end{equation}
for every $x \in \mathbb{R}^n$, where we use the convention $\sup \emptyset=-\infty$. To see this equivalence, every affine minorant in \eqref{eq:convex-extension-definition} is itself convex and lower-semicontinuous. Conversely, if $c$ is convex and lower-semicontinuous, the Fenchel--Moreau representation writes $c$ as the pointwise supremum of its affine minorants. If also $c(k)\leq g(k)$ on $\mathbb{Z}^n$, then the same
inequality holds for every affine minorant of $c$. Hence $c\leq\widetilde g$.
    
If $p: \mathbb{Z}^n \to [0,+\infty)$ is a discrete log-concave function on $\mathbb{Z}^n$ and $f=e^{-\widetilde{g}}$ is its log-concave extension on $\mathbb{R}^n$, then 
\begin{equation}\label{eq:extension-positive}
\conv(\supp(p)) \subseteq \{x:f(x)>0\}.
\end{equation}
We now collect some properties of the convex extension and provide a necessary and sufficient condition for the integrability of $f$, when $p$ is summable.

\begin{lemma}\label{lem:basic}
Let $g:\mathbb{Z}^n\to\mathbb{R}\cup \{+\infty\}$, not identically equal to $+\infty$, with $\sum_{k\in \mathbb{Z}^n}e^{-g(k)}<+\infty$.
\begin{enumerate}
\item[{\rm (i)}] $\widetilde{g}$ is a convex and lower-semicontinuous function that is bounded from below and satisfies $\widetilde{g}(k)\leq g(k)$ for every $k\in\mathbb{Z}^n$. In particular, $\widetilde{g}$ is not identically equal to $+\infty$.
\item[{\rm (ii)}] If $g$ is convex extensible, then for every $s\in\mathbb{R}$ the set
$$\mathbb{Z}^n\cap\{x:\widetilde{g}(x)\leq s\}=\{k\in\mathbb{Z}^n:\ g(k)\leq s\}$$ is finite.
\end{enumerate}
\end{lemma}

\begin{proof}
(i) The summability of $e^{-g}$ implies that $g$ is bounded from below by some $m \in \mathbb{R}$. Then, the function $a\equiv m$ is affine and satisfies $a(k) \leq g(k)$ for every $k \in \mathbb{Z}^n$. Therefore, $\widetilde{g}\geq m$. Since $\widetilde{g}$ is a supremum of affine functions, it is convex and lower-semicontinuous. The fact that $\widetilde{g}(k)\leq g(k)$ for every $k\in\mathbb{Z}^n$ follows immediately from the definition of $\widetilde{g}$. Then, as $g$ is not identically equal to $+\infty$, the same holds true for $\widetilde{g}$.

(ii) By convex extensibility, $\widetilde{g}(k)=g(k)$ on $\mathbb{Z}^n$, which gives the equality of the two sets. If $g(k)\leq s$
then $e^{-g(k)}\geq e^{-s}$, so the set has at most $e^{s}\sum_ke^{-g(k)}$ elements.
\end{proof}

\begin{lemma}\label{lem:equivalent-condition}
Let $p: \mathbb{Z}^n \to [0,+\infty)$ be a discrete log-concave function with $\sum_{k \in \mathbb{Z}^n}p(k)<+\infty$. Write $p=e^{-g}$ and denote by $f=e^{-\widetilde g}$ its log-concave extension. Then the following are equivalent:
\begin{enumerate}
\item[{\rm (i)}] $f$ is integrable.
\item[{\rm (ii)}] There exist $a>0$ and $b \in \mathbb{R}$ such that $\widetilde g(x) \geq a\|x\|_2-b$ for every $x \in \mathbb{R}^n$.
\item[{\rm (iii)}] There exist $a>0$ and $b \in \mathbb{R}$ such that $ g(k) \geq a\|k\|_2-b$ for every $k \in \mathbb{Z}^n$.
\end{enumerate}
\end{lemma}

\begin{proof}
Assume that (i) holds. Since $\supp(p)$ is full-dimensional, by \eqref{eq:extension-positive} the set $\{x:f(x)>0\}$ has non-empty interior. Therefore, $$0<\int_{\mathbb{R}^n} f(x) \, dx<+\infty$$ and \cite[Lemma~2.2.1]{BGVV-book} yields (ii). The converse implication is immediate. If (ii) holds true, then convex extensibility gives (iii).

Finally, assume that (iii) holds. The function $c(x):=a\|x\|_2-b$
is lower-semicontinuous, convex, and $c(k)\leq g(k)$ for every $k \in \mathbb{Z}^n$. By \eqref{eq:alternative-representation}, we get $c\leq\widetilde g$ and hence (ii).
\end{proof}

%%%%%%%%%%%%%%%%%%%%%%%%%%%%%%%%%%%%%%%%%%%%%%%%%%%%%%%%%%%%%%%%%%%%%%%%%%%%%%%%%%%%%%%%%%%%%%%%%%%%%%%%%%%%%%%%%%%%%%%%%%%%%%
\section{Convexity and lattices}\label{sec:tools}
%%%%%%%%%%%%%%%%%%%%%%%%%%%%%%%%%%%%%%%%%%%%%%%%%%%%%%%%%%%%%%%%%%%%%%%%%%%%%%%%%%%%%%%%%%%%%%%%%%%%%%%%%%%%%%%%%%%%%%%%%%%%%%

In this section, we provide the necessary tools for the proof of Theorem~\ref{thm:extension-integrability}. We begin with the following proposition, which establishes a dichotomy for convex functions.
\begin{proposition}\label{prop:convex-dichotomy}
Let $\varphi:\mathbb{R}^n\to \mathbb{R} \cup\{+\infty\}$ be a convex and lower-semicontinuous function that is bounded from below and not identically equal to $+\infty$.
\begin{enumerate}
\item[{\rm (i)}] If the sublevel set $K=\{ x:\varphi(x)\leq s\}$ is non-empty and unbounded for some $s\in\mathbb{R}$, then there exists a vector $u \in S^{n-1}$ such that
$\varphi(x+tu)\leq\varphi(x)$ for every $x\in\mathbb{R}^n$ and $t\geq0$.
\item[{\rm (ii)}] If every non-empty sublevel set $\{ x:\varphi(x)\leq s\}$ is bounded, then there exist $a>0$ and $b\in\mathbb{R}$ with $\varphi(x)\geq a\|x\|_2-b$ for every $x\in\mathbb{R}^n$.
\end{enumerate}
\end{proposition}

\begin{proof}
(i) Since $\varphi$ is convex and lower-semicontinuous, the sublevel set $K$ is closed and convex. Theorem~\ref{thm:rec-cone-non-trivial} then yields a vector $u \in \rec(K)$ with $\|u\|_2=1$. Fix
$x\in\mathbb{R}^n$ and $t\geq 0$. If $\varphi(x)=+\infty$,
there is nothing to prove. Thus, suppose that $\varphi(x)<+\infty$. Choose an arbitrary $y\in K$. Since $u\in\rec(K)$,
we have
$y+Tu\in K$ for every $T\geq 0$,
and hence $\varphi(y+Tu)\leq s$. For $T>t$, the convexity of $\varphi$ gives
\begin{equation}\label{eq:phi-convex-inequality}
\varphi\left(\left(1-\frac{t}{T}\right)x
+\frac{t}{T}(y+Tu)\right)\leq
\left(1-\frac{t}{T}\right)\varphi(x)+\frac{t}{T}s.
\end{equation}
Moreover,
$$\left(1-\frac{t}{T}\right)x+\frac{t}{T}(y+Tu)=x+tu+\frac{t}{T}(y-x)\longrightarrow x+tu,$$
as $T\to+\infty$. Therefore, by the lower-semicontinuity of $\varphi$ and \eqref{eq:phi-convex-inequality},
$$\varphi(x+tu)\leq\liminf_{T\to+\infty}\varphi\left(x+tu+\frac{t}{T}(y-x)\right)\leq \varphi(x).$$
Thus,
$\varphi(x+tu)\leq\varphi(x)$
for every $x\in\mathbb{R}^n$ and $ t\geq 0$, which completes the proof.

(ii) Let $m=\inf\varphi\in \mathbb{R}$ and $s_0=m+1$. Choose $x_0$ with $\varphi(x_0)<s_0$ and set $\delta=s_0-\varphi(x_0)>0$.
The set $\{x:\varphi(x)\leq s_0\}$ is bounded, hence it is contained in $B(x_0,R)$ for some $R>0$.
Let $\|x-x_0\|_2\geq R$ with $\varphi(x)<+\infty$. Set now $t=R/\|x-x_0\|_2$ and $y=x_0+t(x-x_0)$. Then $t \in (0,1]$ and $y\notin B(x_0,R)$, which implies that $\varphi(y)>s_0$. By convexity of $\varphi$ we obtain
$$t\varphi(x) \geq \varphi(y)-(1-t)\varphi(x_0) > s_0-\varphi(x_0)+t\varphi(x_0) \geq \delta+tm.$$
Hence, $$\varphi(x)>\frac{\delta}{R}\|x-x_0\|_2+m \geq \frac{\delta}{R}\|x\|_2-\left(\frac{\delta}{R}(\|x_0\|_2+R)-m\right).$$ Observe that the last lower bound is less than $m$ when $\|x-x_0\|_2<R$. Since $\varphi \geq m$, this concludes the proof.
\end{proof}

Let now $u \in S^{n-1}$. We write $$h_u(x)=\langle x,u\rangle, \quad P_{u^\perp}(x)=x-\langle x,u \rangle u.$$ Observe that $\operatorname{ker} P_{u^\perp}=\mathbb{R}u$ and $\|x\|_2^2=\|P_{u^\perp}(x)\|_2^2+h_u(x)^2$. Denote by $\Gamma_u=P_{u^\perp}(\mathbb{Z}^n)$ the additive subgroup obtained
by projecting all integer vectors onto $u^\perp$.

\begin{lemma}\label{lem:irrational-group}
Let $n\geq2$ and $u \in S^{n-1}$ be an irrational unit vector. Then $P_{u^\perp}$ is injective on $\mathbb{Z}^n$ and $$u^\perp=\spn \Gamma_u.$$ 
In addition, for every $\rho>0$ the set $$\Gamma_u(\rho)=\{\gamma\in\Gamma_u:\ \|\gamma\|_2<\rho\}$$ is infinite. In particular, $\Gamma_u$ is not discrete.
\end{lemma}

\begin{proof}
If $k_1,k_2 \in \mathbb{Z}^n$ with $P_{u^\perp}(k_1)=P_{u^\perp}(k_2)$, then $k_1-k_2\in\mathbb{R} u\cap\mathbb{Z}^n$. This gives $k_1=k_2$, as $u$ is irrational. Since $\mathbb{Z}^n$ spans $\mathbb{R}^n$ and $P_{u^\perp}$ is onto $u^\perp$, we get that $\Gamma_u$ spans $u^\perp$.

Suppose that for some $\rho>0$ the set $\Gamma_u(\rho)$ is finite. Then there exists $\delta\in(0,\rho)$ with $\|\gamma\|_2\geq\delta$
for every $\gamma\in\Gamma_u\setminus\{0\}$. For $N\in\mathbb{N}$ let $$A_N=\{k\in\mathbb{Z}^n: \max_{1 \leq i \leq n}|k_i|\leq N\},$$ with cardinality
$(2N+1)^n$. For distinct $k_1,k_2\in A_N$ we have $$P_{u^\perp}(k_1)-P_{u^\perp}(k_2)\in\Gamma_u\setminus\{0\},$$
since $P_{u^\perp}$ is injective on $\mathbb{Z}^n$. Hence, $$\|P_{u^\perp}(k_1)-P_{u^\perp}(k_2)\|_2\geq\delta.$$ Consequently, the $(n-1)$-dimensional balls $B_{u^\perp}(P_{u^\perp}(k),\delta/2)$, $k\in A_N$, are pairwise disjoint and they are contained in 
$B_{u^\perp}(0,\sqrt nN+\delta/2)$, because $\|P_{u^\perp}(k)\|_2\leq\|k\|_2\leq\sqrt nN$. Comparing volumes,
$$(2N+1)^n(\delta/2)^{n-1}\leq(\sqrt nN+\delta/2)^{n-1}.$$
This yields a contradiction for sufficiently large $N$.
\end{proof}

\begin{lemma}\label{lem:half-tubes}
Let $n\geq2$ and $u \in S^{n-1}$ be an irrational unit vector. Let also $K\subseteq\mathbb{R}^n$ be a set that contains finitely many integer vectors and satisfies $K+tu\subseteq K$ for every $t\geq0$. Then for every compact $C\subseteq K$,
$$\inter_{u^\perp}\bigl(P_{u^\perp}(C)\bigr)\cap\Gamma_u=\emptyset.$$
Moreover, if $K$ is open, then $$P_{u^\perp}(K)\cap\Gamma_u=\emptyset.$$
\end{lemma}

\begin{proof}
Suppose $q_0\in\inter_{u^\perp}(P_{u^\perp}(C))\cap\Gamma_u$. Write $q_0=P_{u^\perp}(k_0)$ with $k_0\in\mathbb{Z}^n$ and choose $\rho>0$ with
$$ B_{u^\perp}(q_0,\rho)\subseteq P_{u^\perp}(C).$$ Let $M=\max_{y \in C}h_u(y)<+\infty$. By Lemma~\ref{lem:irrational-group} and the injectivity of
$P_{u^\perp}$ on $\mathbb{Z}^n$, the set $$A=\{m\in\mathbb{Z}^n:P_{u^\perp}(m) \in \Gamma_u(\rho)\}$$ is infinite. For every
$D>0$, we have that $$\{m\in A:\ |h_u(m)|\leq D\} \subseteq B\left(0, \sqrt{\rho^2+D^2}\right).$$  Hence the set on the left-hand side is finite. Thus, $$ \widetilde A=\{m \in A:\ |h_u(m)|\geq M-h_u(k_0)\}$$ is infinite. For $m \in \widetilde A$ choose a sign $\sigma_m\in\{\pm1\}$ with $$\sigma_m h_u(m)=|h_u(m)|$$ and set
$k_m=k_0+\sigma_m m\in\mathbb{Z}^n$. Then
$$P_{u^\perp}(k_m)=q_0+\sigma_m P_{u^\perp}(m)\in B_{u^\perp}(q_0,\rho)\subseteq P_{u^\perp}(C).$$ So there exists $y\in C$ with
$P_{u^\perp}(y)=P_{u^\perp}(k_m)$, which implies that $k_m=y+tu$ with $t=h_u(k_m)-h_u(y)$. Since
$$h_u(k_m)=h_u(k_0)+|h_u(m)|\geq M\geq h_u(y),$$ we have $t\geq0$ and therefore $k_m\in K$.
The map $$m\longmapsto k_m, \quad m \in \widetilde A$$ is at most two-to-one. Hence $K\cap\mathbb{Z}^n$ is infinite, as $\widetilde A$ is infinite, which is a contradiction.

If $K$ is open and $q\in P_{u^\perp}(K)\cap\Gamma_u$, choose $y\in K$ with $P_{u^\perp}(y)=q$ and $r>0$ with $\overline B(y,r)\subseteq K$.
Then $C=\overline B(y,r)$ is compact, $C\subseteq K$, and $P_{u^\perp}(C)=\overline B_{u^\perp}(q,r)$ has $q$ in its interior,
contradicting the first part of the lemma.
\end{proof}

\begin{lemma}\label{lem:avoid}
Let $n\geq1$ and $\Gamma\subseteq\mathbb{R}^n$ be an additive subgroup, which is not discrete, and spans $\mathbb{R}^n$. Let $K\subseteq\mathbb{R}^n$ be a non-empty, open, convex set with $K\cap\Gamma=\emptyset$. Then $n\geq2$, and there exist an integer
$d$ with $1\leq d\leq n-1$, a subspace $F$ of $\mathbb{R}^n$ with $\dim F=d$, a surjective linear map $T:\mathbb{R}^n\to F$, and a lattice $L\subseteq F$ such that
$$T(\Gamma)\subseteq L, \quad T(K)\cap L=\emptyset.$$
\end{lemma}

\begin{proof}
Let $G=\overline\Gamma$. Since subtraction is a continuous function, the set $G$ is a closed additive subgroup of $\mathbb{R}^n$.
It is not discrete, because it contains the non-discrete subgroup $\Gamma$. Apply
Theorem~\ref{thm:group-structural} and write 
$$G=V+\mathbb{Z} v_{p+1}+\cdots+\mathbb{Z} v_q,
\quad V:=\spn\{v_1,\ldots,v_p\},$$
where $v_1,\ldots,v_q$ are linearly independent and $\dim V=p\geq1$, since $G$ is not discrete. Define
$$L:=P_{V^\perp}(G)=\mathbb{Z} P_{V^\perp}(v_{p+1})+\cdots+\mathbb{Z} P_{V^\perp}(v_q)\subseteq V^\perp.$$
The vectors $P_{V^\perp}(v_{p+1}),\ldots,P_{V^\perp}(v_q)$ are linearly independent since $\operatorname{ker} P_{V^\perp}=V$ and $v_1,\ldots,v_q$ are linearly independent. These projected vectors also span $V^\perp$. To see this, recall that $\Gamma$ spans $\mathbb{R}^n$ and $P_{V^\perp}$
is onto $V^\perp$. Therefore, $P_{V^\perp}(\Gamma)$ spans $V^\perp$. Since
$P_{V^\perp}(\Gamma)\subseteq P_{V^\perp}(G)$, we get the claim. Consequently,
$$q-p=\dim V^\perp=n-p,$$
so $q=n$, and $P_{V^\perp}(v_{p+1}),\ldots,P_{V^\perp}(v_n)$ form a basis of $V^\perp$.
It follows that $L$ is a lattice in $V^\perp$. In particular,
$$P_{V^\perp}(\Gamma)\subseteq P_{V^\perp}(G)=L.$$
Set $F=V^\perp$, $d=\dim V^\perp$ and $T=P_{V^\perp}$. It remains to show that $T(K)$ does not intersect $L$. 

First observe that
$K\cap G=\emptyset$. Assuming otherwise, if $x\in K\cap G$, there exists $r>0$ with $B(x,r)\subseteq K$, since $K$ is open.
But $x\in G=\overline \Gamma$, so this ball must intersect $\Gamma$, contradicting
$K\cap\Gamma=\emptyset$.

Now suppose, to the contrary, that $x\in K$ and $T(x) \in L$. Then there exists some $\gamma\in G$ with $T(x)=T(\gamma)$. Hence, $$x-\gamma\in\operatorname{ker} T=V\subseteq G.$$ Since $G$ is an additive
group, this implies $x\in G$, contradicting $K\cap G=\emptyset$.
Thus $T(K)\cap L=\emptyset$.

Finally $$d=n-p\leq n-1,$$ as $p\geq1$. Also $d \geq 1$, because if $d=0$, then
$V=\mathbb{R}^n$ and therefore $G=\mathbb{R}^n$, which is incompatible with the non-empty set $K$ being disjoint from $G$. Thus $1\leq d\leq n-1$, and in particular $n\geq2$.
\end{proof}

We will use a result from the geometry of numbers. To this end, we extend the notation $h_v(x)=\langle x,v\rangle$ to every $v \in \mathbb{R}^n$.

\begin{theorem}[Flatness theorem]\label{thm:flatness-theorem}
For every $n\geq1$ there exists a constant $\Flt(n)>0$ such that for every lattice $L$ in $\mathbb{R}^n$ and every convex body $K$ in $\mathbb{R}^n$ with $K\cap L=\emptyset$, there exists some $c\in L^\ast\setminus\{0\}$ with
$$\max_{x\in K}h_c(x)-\min_{x\in K}h_c(x) \leq \Flt(n).$$
\end{theorem}

For a proof of this result, see \cite[Theorem~8.3]{Barvinok-2002}. The best known upper bound $\Flt(n)=O(n\sqrt{\log n})$ was established in \cite[Corollary~1.4]{Letwin-Reis-Rothvoss2026}. However, the flatness theorem is stated for convex bodies. The following consequence is what we need.

\begin{proposition}\label{prop:flatness-extended}
Let $L$ be a lattice in $\mathbb{R}^n$ and $K\subseteq\mathbb{R}^n$ be a non-empty, open and convex set with $K\cap L=\emptyset$. Then there exists
$c\in L^\ast\setminus\{0\}$ with $$\sup_{x\in K} h_c(x)-\inf_{x\in K}h_c(x)\leq\Flt(n).$$ In particular, the linear functional $h_c$ is bounded on $\overline K$ and satisfies $h_c(L) \subseteq \mathbb{Z}$.
\end{proposition}

\begin{proof}
Fix $x_0\in K$ and $r>0$ with $\overline B(x_0,r)\subseteq K$. Choose a dense sequence $(y_i)_{i \in \mathbb{N}}$ in $K$. We define the increasing sequence of convex bodies $(K_j)_{j \in \mathbb{N}}$, with
$$K_j=\conv\bigl(\overline B(x_0,r)\cup\{y_1,\dots,y_j\}\bigr), \quad j \in \mathbb{N}.$$ Each $K_j$ is contained in $K$, so
$K_j\cap L=\emptyset$. By Theorem~\ref{thm:flatness-theorem} there exists some $c_j\in L^\ast\setminus\{0\}$ with
$$\max_{x\in K_j}h_{c_j}(x)-\min_{x\in K_j}h_{c_j}(x)\leq\Flt(n).$$ Since $\overline B(x_0,r) \subseteq K_j$, we also get
$$2r\|c_j\|_2 \leq \max_{x\in K_j}h_{c_j}(x)-\min_{x\in K_j}h_{c_j}(x),$$ which gives $\|c_j\|_2\leq\Flt(n)/(2r)$. Hence, since $L^\ast$ is a lattice, the vectors $c_j$ can take only finitely many values. Therefore, there exists $c \in L^\ast\setminus\{0\}$, which is equal to $c_j$ for infinitely
many $j$. 

If $i_1,i_2\in\mathbb{N}$, choose $j\geq\max\{i_1,i_2\}$  such that $c_j=c$. Then $y_{i_1},y_{i_2}\in K_j$ and we obtain
$$h_c(y_{i_1})-h_c(y_{i_2})\leq\Flt(n).$$ Since $(y_i)_{i \in \mathbb{N}}$ was chosen to be dense in $K$, the continuity of $x \mapsto h_c(x)$ yields
$$\sup_{x \in K}h_c(x)-\inf_{x \in K}h_c(x)\leq\Flt(n).$$ To conclude, since $c \in L^\ast$, we get that $h_c(L) \subseteq \mathbb{Z}$, while the continuity of $h_c$ implies that the functional is bounded on $\overline K$.
\end{proof}

%%%%%%%%%%%%%%%%%%%%%%%%%%%%%%%%%%%%%%%%%%%%%%%%%%%%%%%%%%%%%%%%%%%%%%%%%%%%%%%%%%%%%%%%%%%%%%%%%%%%%%%%%%%%%%%%%%%%%%%%%%%%%%%%%%%%
\section{Integrability of the log-concave extension}\label{sec:integrability}
%%%%%%%%%%%%%%%%%%%%%%%%%%%%%%%%%%%%%%%%%%%%%%%%%%%%%%%%%%%%%%%%%%%%%%%%%%%%%%%%%%%%%%%%%%%%%%%%%%%%%%%%%%%%%%%%%%%%%%%%%%%%%%%%%%%%

In this section we prove Theorem~\ref{thm:extension-integrability}. We first show that a suitable restriction of a convex extensible function is also convex extensible.

\begin{lemma}\label{lem:affine-restriction-extensible}
Let $g:\mathbb{Z}^n\to \mathbb{R} \cup \{+\infty\}$ be a convex extensible function and $k_0\in\mathbb{Z}^n$ with $g(k_0)<+\infty$. Assume that $F\subseteq\mathbb{R}^n$ is a rational subspace of dimension $d$. If $v_1,\ldots,v_d \in \mathbb{Z}^n$ form a basis of $F$, let $B$ be the $n\times d$ matrix whose columns are $v_1,\dots,v_d$. Define $$g_B:\mathbb{Z}^d\to\mathbb{R} \cup \{+\infty\}, \quad g_B(z)=g(k_0+Bz).$$ Then $g_B$ is
convex extensible, and 
\begin{equation}\label{eq:sums-inequality}
\sum_{z\in\mathbb{Z}^d}e^{-g_B(z)}\leq\sum_{k\in\mathbb{Z}^n}e^{-g(k)}.
\end{equation}
\end{lemma}

\begin{proof}
To begin with, $g_B$ is not identically equal to $+\infty$, since $g_B(0)=g(k_0)$. The map $z\mapsto k_0+Bz$ is injective, because $v_1,\ldots,v_d$ are linearly independent. This gives \eqref{eq:sums-inequality}. 

The fact that $\widetilde{g_B}\leq g_B$ on $\mathbb{Z}^d$ follows directly from the definition of $\widetilde {g_B}$. Conversely, let $z_0\in\mathbb{Z}^d$ and set $k_1=k_0+Bz_0$. Let $M<g_B(z_0)$. Since $g$ is convex extensible we get $$\widetilde{g}(k_1)=g(k_1)=g_B(z_0)>M.$$ Therefore, there exists an affine function $a:\mathbb{R}^n \to \mathbb{R}$, with $a\leq g$ on $\mathbb{Z}^n$ and $a(k_1)>M$. The
function $a_1(y)=a(k_0+By)$ is affine on $\mathbb{R}^d$, and for $z\in\mathbb{Z}^d$ $$a_1(z)\leq g(k_0+Bz)=g_B(z).$$ Hence, we obtain $$\widetilde{g_B}(z_0)\geq a_1(z_0)=a(k_1)>M.$$ Since $M<g_B(z_0)$ was arbitrary, we deduce that $\widetilde{g_B}(z_0)\geq g_B(z_0)$, and thus we have equality. This completes the proof.
\end{proof}

We proceed to the proof of Theorem~\ref{thm:extension-integrability}. Recall first the equivalent characterization provided in Lemma~\ref{lem:equivalent-condition}.

\begin{proof}[Proof of Theorem~$\ref{thm:extension-integrability}$]
We will prove the statement by induction on $n\geq1$. The cases $n=1,2$ follow from \cite[Proposition~3.6, Proposition~3.16]{BP-discrete}, respectively. Those results apply to summable discrete log-concave functions after dividing $p$ by $\sum_{k \in \mathbb{Z}^n} p(k)$. This multiplies its log-concave extension by a positive constant, so it does not affect its integrability. Let now $n \geq 3$ and assume that the statement holds true for every $1\leq d<n$. Write $p=e^{-g}$. We will show that there exist $a>0$ and $b \in \mathbb{R}$ such that $$g(k) \geq a\|k\|_2-b$$ for every $k \in \mathbb{Z}^n$. Suppose otherwise and set $$S=\{k \in \mathbb{Z}^n:g(k)<+\infty\}=\supp(p).$$

\textbf{Step 1: a recession direction.}
By Lemma~\ref{lem:basic} (i) the function $\varphi=\widetilde{g}$ satisfies the hypotheses of Proposition~\ref{prop:convex-dichotomy}. Since the conclusion of (ii) fails, there exists a vector $u \in S^{n-1}$ with
\begin{equation}\label{eq:recession}
\widetilde{g}(x+tu)\leq\widetilde{g}(x)\quad\text{for every }x\in\mathbb{R}^n,\ t\geq0 .
\end{equation}

\medskip

\textbf{Step 2: $u$ is irrational.}
Suppose $v\in\mathbb{R} u\cap\mathbb{Z}^n$, $v\neq0$. Replacing $v$ by $-v$, we may assume that $v=\lambda u$ with $\lambda>0$. Fix
$k_0\in S$. For $m\in\mathbb{N}$, convex extensibility and \eqref{eq:recession} give $$g(k_0+mv)\leq g(k_0).$$ Thus $\{k \in \mathbb{Z}^n:\ g(k)\leq g(k_0)\}$ is infinite, contradicting Lemma~\ref{lem:basic} (ii).
So $u$ is irrational. 

\medskip

\textbf{Step 3: half-tubes contain finitely many lattice points.}
Let $A\subseteq S$ be finite and non-empty, $M=\max_{k \in A}g(k)$, and $K=\{x:\widetilde{g}(x)\leq M\}$. Then $K$ is closed and convex. Therefore, since $A\subseteq K$, we get $\conv (A) \subseteq K$, while \eqref{eq:recession} gives
 $$K+tu\subseteq K \quad \text{for every } t \geq 0.$$  
Lemma~\ref{lem:basic} (ii) implies that $K\cap\mathbb{Z}^n$ is finite. Applying Lemma~\ref{lem:half-tubes} to the compact set $\conv (A)$ we obtain
\begin{equation}\label{eq:Fint}
\inter_{u^\perp}\bigl(P_{u^\perp}(\conv (A))\bigr)\cap\Gamma_u=\emptyset.
\end{equation}
The last equation holds for every finite and non-empty $A \subseteq S$.
\medskip

\textbf{Step 4: the interior of the convex hull of the projected support does not intersect $\Gamma_u$.}
Let $Q=\conv\big(P_{u^\perp}(S)\big)$. Since $S$ is full-dimensional, $P_{u^\perp}(S)$ affinely spans $u^\perp$. Hence, $\inter_{u^\perp} (Q)\neq\emptyset$. We claim that $$\inter_{u^\perp} (Q)\cap\Gamma_u=\emptyset.$$ Suppose $q\in\inter_{u^\perp} (Q)\cap\Gamma_u$. Choose a simplex $\Delta\subseteq Q$ with $q\in\inter_{u^\perp}(\Delta)$. Each vertex $v_i$ of $\Delta$ is a finite convex
combination of points $P_{u^\perp}(s)$, $s\in S$. Let $A\subseteq S$ be the set of all points $s \in S$ used for the
vertices. Then $A$ is finite and non-empty. Observe that $$v_i\in P_{u^\perp}(\conv (A))$$ for every vertex $v_i$ of $\Delta$. Hence, $\Delta\subseteq P_{u^\perp}(\conv (A))$ and
$$q\in\inter_{u^\perp}\bigl( P_{u^\perp}(\conv (A))\bigr)\cap\Gamma_u,$$ contradicting \eqref{eq:Fint}.

\medskip

\textbf{Step 5: $S$ lies in finitely many parallel rational hyperplanes.}
Regard $u^\perp$ as a Euclidean space of dimension $n-1$. By Lemma~\ref{lem:irrational-group}, the additive subgroup $\Gamma_u$ spans this space and is not discrete. Apply
Lemma~\ref{lem:avoid} in this $(n-1)$-dimensional space, with $\Gamma_u$ and $\inter_{u^\perp} (Q)$. We obtain $1\leq d\leq (n-1)-1=n-2$, a subspace $F$ of $u^\perp$ with $\dim F=d$, a linear surjection
$T:u^\perp\to F$ and a lattice $L\subseteq F$ with $$T(\Gamma_u)\subseteq L, \quad T(\inter_{u^\perp} (Q))\cap L=\emptyset.$$ 
Set $R=T(\inter_{u^\perp} (Q))$ and observe that $R$ is non-empty, open and convex, because $T$ is a surjective linear map.
Proposition~\ref{prop:flatness-extended} gives a non-zero linear functional $c:F\to\mathbb{R}$ such that
$c(L)\subseteq\mathbb{Z}$ and $c$ is bounded on $\overline R$.
Define the linear functional $$\ell=c\circ T\circ P_{u^\perp}:\mathbb{R}^n\to\mathbb{R}.$$ Observe that $\ell$ is non-zero, as $P_{u^\perp}$ and $T$ are surjective, and
$$\ell(\mathbb{Z}^n)=c(T(\Gamma_u))\subseteq c(L)\subseteq\mathbb{Z}.$$ Let $ e_1,\ldots,e_n$ be the standard coordinate vectors of $\mathbb{R}^n$ and set $$a_i:=\ell( e_i).$$ Since every $ e_i$ belongs to $\mathbb{Z}^n$, each $a_i$ is an integer. In particular, the vector $a=(a_1,\ldots,a_n)\in \mathbb{Z}^n \setminus\{0\}$, because $\ell$ is non-zero. By linearity, $\ell(x)=\langle a,x\rangle$. Moreover, as $Q$ is convex and has non-empty interior in $u^\perp$, $$Q\subseteq\overline{\inter_{u^\perp} (Q)}.$$ The map $T$ is continuous, so $$T(Q)\subseteq T\big(\overline{\inter_{u^\perp} Q}\big)\subseteq\overline{T(\inter_{u^\perp} Q)}=\overline R.$$ Since $c$ is bounded on $\overline R$, choose $M>0$ such that $|c(T(q))|\leq M$ for every $q\in Q$. For every $s\in S$, $P_{u^\perp}(s)\in Q$, and hence
$$|\ell(s)|=|c(T(P_{u^\perp}(s)))|\leq M.$$ Consequently, $$J:=\{\langle a,s\rangle: s\in S\}\subseteq\mathbb{Z}\cap[-M,M]$$ is finite and if we set $$S_j:=\{s\in S:\ \langle a,s\rangle=j\}, \quad j \in J,$$ then $S=\bigcup_{j\in J}S_j$ as a disjoint union.

\medskip

\textbf{Step 6: induction on the hyperplane sections.}
Fix $j\in J$ and choose $k_j\in S_j$. Define
$$F_j:=\spn\{s-k_j:s\in S_j\}.$$
Every vector $s-k_j$ is an integer vector, so $F_j$ is a rational subspace. Note that
$F_j\subseteq a^\perp$, which gives $$d_j:=\dim F_j\leq n-1.$$

Suppose first that $d_j\geq1$ and choose a basis $v_1,\ldots,v_{d_j}$ of $F_j$, consisting of integer vectors that satisfy \begin{equation}\label{eq:integer-lattice-basis}
F_j \cap \mathbb{Z}^n=\mathbb{Z}v_1+\cdots+\mathbb{Z}v_{d_j}.
\end{equation}
Let $B$ be the $n\times d_j$ integer matrix with these vectors as columns. By \eqref{eq:integer-lattice-basis}  we get that every integer point of $F_j$ can be written uniquely as $Bz$ with $z\in\mathbb{Z}^{d_j}$.
Define
$$A:\mathbb{R}^{d_j}\to k_j+F_j,\quad A(y)=k_j+By,
$$ and $g_B(z):=g(k_j+Bz)$ for every $z\in\mathbb{Z}^{d_j}$.
The map $A$ is an affine bijection from $\mathbb{R}^{d_j}$ onto $k_j+F_j=\aff (S_j)$.
By Lemma~\ref{lem:affine-restriction-extensible}, $g_B$ is convex extensible and $$\sum_{z \in \mathbb{Z}^{d_j}}e^{-g_{B}(z)}<+\infty.$$

We will show that the support of $e^{-g_B}$ is full-dimensional in $\mathbb{R}^{d_j}$. If $z\in\mathbb{Z}^{d_j}$ with $g_B(z)<+\infty$, then
$A(z)\in S$. Moreover, $A(z)\in k_j+F_j$ and
$$\langle a,A(z)\rangle=\langle a,k_j\rangle=j,$$ so $A(z)\in S_j$. Conversely, if $s\in S_j$, then
$s-k_j\in F_j\cap\mathbb{Z}^n$, and therefore there exists a unique $z\in\mathbb{Z}^{d_j}$
with $s-k_j=Bz$, and thus $s=A(z)$. Consequently,
$$\{z\in\mathbb{Z}^{d_j}:g_B(z)<+\infty\}=A^{-1}(S_j).$$
Since $A^{-1}$ is an affine bijection, we get that $$\aff(A^{-1}(S_j))=A^{-1}(\aff(S_j))=A^{-1}(k_j+F_j)=\mathbb{R}^{d_j}.$$ This shows that the support of $e^{-g_B}$ is full-dimensional. Therefore, the induction hypothesis applied to the discrete log-concave function $e^{-g_B}$ and Lemma~\ref{lem:equivalent-condition} (ii) provide constants $\alpha>0$ and $\beta\in\mathbb{R}$ such that
$$\widetilde{g_B}(y)\geq\alpha\|y\|_2-\beta,$$ for every $y\in\mathbb{R}^{d_j}$. For an integer
$z\in\mathbb{Z}^{d_j}$, Lemma~\ref{lem:basic} (i) also gives $\widetilde{g_B}(z)\leq g_B(z)$.
Hence, for $k=k_j+Bz\in S_j$,
$$
\begin{aligned}
g(k)=g_B(z)&\geq\widetilde{g_B}(z)\geq\alpha\|z\|_2-\beta\\
&\geq\frac{\alpha}{\|B\|_{\mathrm{op}}}\|Bz\|_2-\beta\\
 &=\frac{\alpha}{\|B\|_{\mathrm{op}}}\|k-k_j\|_2-\beta,
\end{aligned}
$$
where $\|B\|_{\mathrm{op}}$ is the operator norm of $B$.

On the other hand, if $d_j=0$, then every $s-k_j$ is zero, so $S_j=\{k_j\}$. Since $g\geq m$ for some $m \in \mathbb{R}$, we have 
$$g(k_j)\geq \|k_j-k_j\|_2+m.$$ 
Thus, in both cases, there are constants $a_j>0$ and
$b_j\in\mathbb{R}$ such that, for every $k\in S_j$,
$$g(k)\geq a_j\|k-k_j\|_2-b_j\geq a_j\|k\|_2-(a_j\|k_j\|_2+b_j).$$
Since $J$ is finite, set $$a:=\min_{j \in J}a_j>0, \quad b:=\max_{j \in J}(a_j\|k_j\|_2+b_j).$$ Then for every $k \in S$ we get $g(k)\geq a\|k\|_2-b$, and the same inequality holds trivially for $k \in \mathbb{Z}^n$ with $g(k)=+\infty$. This contradicts our assumption. The conclusion now follows from Lemma~\ref{lem:equivalent-condition}. 
\end{proof}

\begin{remark}\label{rem:equivalence}\rm
Theorem~\ref{thm:extension-integrability} combined with \cite[Proposition~3.8]{BP-discrete} induces an equivalence between log-concavity and discrete log-concavity. Strictly speaking, a summable and discrete log-concave function on $\mathbb{Z}^n$ gives an integrable and upper-semicontinuous log-concave function on $\mathbb{R}^n$, with full-dimensional support. Conversely, if $f$ is an integrable and upper-semicontinuous log-concave function on $\mathbb{R}^n$, with $\{x:f(x)>0\}\cap \mathbb{Z}^n$ to be full-dimensional, then its restriction on $\mathbb{Z}^n$ is a summable and discrete log-concave function.
\end{remark}

%%%%%%%%%%%%%%%%%%%%%%%%%%%%%%%%%%%%%%%%%%%%%%%%%%%%%%%%%%%%%%%%%%%%%%%%%%%%%%%%%%%%%%%%%%%%%%%%%%%%%%%%%%%%%%%%%%%%%%%%%%%%%%%%%%%%%%%%%%%%%%%%
\section{Discrete log-concave probability measures}\label{sec:probability-measures}
%%%%%%%%%%%%%%%%%%%%%%%%%%%%%%%%%%%%%%%%%%%%%%%%%%%%%%%%%%%%%%%%%%%%%%%%%%%%%%%%%%%%%%%%%%%%%%%%%%%%%%%%%%%%%%%%%%%%%%%%%%%%%%%%%%%%%%%%%%%%%%%%

\subsection{On the integral of the log-concave extension}\label{subsec:extension-integral}

The proof of \cite[Proposition~3.6]{BP-discrete} shows that if $p$ is a one-dimensional discrete log-concave probability mass function and $f$ is its log-concave extension, then $$\int_{\mathbb{R}} f(x) \, dx \leq 2.$$ The question that arises is whether we can get an upper bound for the integral of the log-concave extension of every discrete log-concave probability mass function $p:\mathbb{Z}^n \to [0,1)$, depending only on the dimension $n$. The answer, however, is negative.

\begin{proposition}\label{prop:unbounded-integral}
For every $n\geq 2$ and every $M>0$, there exists a
discrete log-concave probability measure on $\mathbb Z^n$
whose log-concave extension $f$ satisfies
$$\int_{\mathbb{R}^n }f(x)\,dx>M.$$
\end{proposition}

\begin{proof}
We first consider the case $n=2$. For every $m\in\mathbb N$,
let
$$K_m=\conv\{(0,0),(0,1),(m,1)\}$$
and define the probability mass function
$$ p_m(k)=\begin{cases}
        \frac{1}{2}, & k=(0,0),\\
        \frac{1}{2(m+1)}, & k=(j,1),\quad j=0,\ldots,m,\\
        0, & \text{otherwise}.
    \end{cases}
$$
We denote by $\lambda_m$ the corresponding probability measure. The function $g_m=-\log p_m$ is convex extensible, since
it coincides on $\mathbb Z^2$ with the lower-semicontinuous
convex function
$$G_m(x,y)=
    \begin{cases}
        \log 2+y\log(m+1), & (x,y)\in K_m,\\
        +\infty, & \text{otherwise}.
    \end{cases}
$$
Moreover, since $G_m$ is affine on $K_m$ and agrees with
$g_m$ at its vertices, convexity implies that
$\widetilde g_m=G_m$. Thus, $p_m$ is discrete log-concave
and its log-concave extension is
$$ f_m(x,y)=\frac{1}{2}(m+1)^{-y}\mathbf{1}_{K_m}(x,y).$$
In particular, if $(x,y)\in \frac{1}{2} K_m$,
we have $0 \leq y \leq 1/2$, which implies that
$$f_m(x,y)\geq\frac{1}{2\sqrt{m+1}}.$$
It follows that
$$\int_{\mathbb{R}^2}f_m(x,y)\,dx\, dy\geq\frac{\vol_2(\frac{1}{2} K_m)}{2\sqrt{m+1}}=\frac{m}{16\sqrt{m+1}}\longrightarrow+\infty,$$
as $m\to+\infty$.

For $n\geq 3$ and $m \in \mathbb{N}$, consider the probability measure
$$\mu_m^{(n)}=\lambda_m \otimes \underbrace{\nu \otimes \cdots \otimes \nu}_{n-2\text{ times}},$$
where $\nu$ is the uniform probability measure on $\{0,1\}$. Observe that $\nu$ is discrete log-concave, with log-concave extension $$f(x)=\frac{1}{2}\mathbf{1}_{[0,1]}(x).$$ The argument of \cite[Proposition~3.7]{BP-discrete} implies that $\mu_m^{(n)}$ is discrete log-concave, with log-concave extension
\begin{align*}
    f_m^{(n)}(x)&=f_m(x_1,x_2) \prod_{i=3}^{n}f(x_i)\\
    &=\frac{1}{2^{n-2}}f_m(x_1,x_2)
    \mathbf{1}_{[0,1]^{n-2}}(x_3,\ldots,x_n).
\end{align*}
Consequently,
$$\int_{\mathbb{R}^n}f_m^{(n)}(x)\,dx=\frac{1}{2^{n-2}}\int_{\mathbb R^2}f_m(x_1,x_2)\,dx_1\,dx_2\longrightarrow+\infty,
$$ as $m \to +\infty$. This completes the proof.
\end{proof}

Nevertheless, we may achieve an upper bound if we assume that $p$ is even.

\begin{proposition}
    If $\mu$ is a symmetric discrete log-concave probability measure on $\mathbb{Z}^n$, with probability mass function $p$ and log-concave extension $f$, then $$\int_{\mathbb{R}^n} f(x)\, dx \leq 2^n.$$
\end{proposition}

\begin{proof}
    Write $p=e^{-g}$ and $f=e^{-\widetilde{g}}$. Since $g$ is even, an affine function $a$ satisfies $a(k) \leq g(k)$ for every $k \in \mathbb{Z}^n$ if and only if $b(x)=a(-x)$ does the same. Consequently, $\widetilde{g}$ and thus $f$, are even. For every $s>0$, the set $$K_s=\{x: f(x) \geq s\}$$ is convex, compact and symmetric by Theorem~\ref{thm:extension-integrability} and Lemma~\ref{lem:basic} (i). Minkowski's theorem (see (3.14) in \cite{Tao-Vu}) yields $$\vol_n(K_s) \leq 2^n |K_s \cap \mathbb{Z}^n|,$$
    where the above inequality holds trivially if $K_s$ has empty interior. Tonelli's theorem gives
\begin{align*}
\int_{\mathbb R^n}f(x)\,dx
&=\int_0^\infty\vol_n(K_s)\,ds\leq2^n\int_0^\infty|K_s\cap\mathbb Z^n|\,ds\\
&=2^n\sum_{k\in\mathbb Z^n}\int_0^\infty\mathbf{1}_{\{p(k)\geq s\}}\,ds=2^n\sum_{k\in\mathbb Z^n}p(k)=2^n.
\end{align*}
This concludes the proof.
\end{proof}

\subsection{Half-space depth}

In this subsection we prove Theorem~\ref{thm:depth-upper-bound}. We first establish the desired estimate for uniform probability measures on finite subsets of $\mathbb{Z}^n$ of the form $K\cap\mathbb{Z}^n$, where $K \subseteq \mathbb{R}^n$ is convex. Recall that a lattice polytope is a polytope whose vertices belong to $\mathbb{Z}^n$. It follows from \cite[Theorems~2, 4 and~5]{AGPSW} that, for every $n\geq 2$, there exists a constant $A_n\geq 1$ such that every non-empty lattice polytope $P\subseteq\mathbb{R}^n$ satisfies
\begin{equation}\label{eq:lattice-vertices}
 |\operatorname{vert}(P)|\leq A_n |P\cap\mathbb{Z}^n|^{\frac{n-1}{n+1}},
\end{equation}
where $\operatorname{vert}(P)$ denotes the set of vertices of $P$. Note that, by an invertible affine change of coordinates, the same estimate holds with $\mathbb{Z}^n$ replaced by a translate of any lattice in $\mathbb{R}^n$.

From now on, for every $n \geq 1$ we set $$\beta_n=\frac{2}{n+1}, \quad \alpha_n=1-\beta_n=\frac{n-1}{n+1}.$$

\begin{lemma}\label{lem:uniform-depth}
Let $n\geq 2$ and $S\subseteq\mathbb{Z}^n$ be a non-empty finite set such that $\conv(S)\cap\mathbb{Z}^n=S$. If $\nu$ is the uniform probability measure on $S$, then for every $t>0$,
$$ \nu(\{x:q_\nu(x)\leq t\})\leq B_n t^{\beta_n},$$
where $B_n \geq 1$ is a constant depending only on $n$.
\end{lemma}

\begin{proof}
Set $N=|S|$ and $k=\lfloor tN\rfloor$. Then $$\{x \in S:q_\nu(x) \leq t\}=S_k,$$ where 
$$ S_k=\{x\in S: \text{there exists a closed half-space }H\ni x\text{ with }|H\cap S|\leq k\}.$$ If $k=0$, then $S_k=\emptyset$ and the inequality holds trivially. Suppose now that $k \geq 1$.
We will show that
\begin{equation}\label{eq:shallow-lattice-points}
 |S_k|\leq B_n N^{\alpha_n} k^{1-\alpha_n}.
\end{equation}
By Bertrand's postulate, there exists a prime number $r$ with $2k<r<4k$. Let $U$ be uniformly distributed in $\mathbb F_r^n$, where $\mathbb F_r=\mathbb{Z}/r\mathbb{Z}$. For each $j\in\mathbb F_r$ we set
$$S_j(U)=\{x\in S:\langle U,x\rangle=j\pmod{r}\}.$$
The sets $S_j(U)$ form a partition of $S$. If $S_j(U)$ is non-empty and $x_0 \in S_j(U)$, we can write $S_j(U)=S \cap \widetilde{L}$, where $\widetilde{L}=L+x_0$ and $$L=\{z \in \mathbb{Z}^n: \langle U,z\rangle=0 \pmod{r}\}$$ is a lattice in $\mathbb{R}^n$, as it satisfies $$r\mathbb{Z}^n \subseteq L \subseteq \mathbb{Z}^n.$$ Since $\conv(S)\cap\mathbb{Z}^n=S$, we have
$$ \conv(S_j(U))\cap \widetilde{L}=S_j(U).$$
Consequently, by \eqref{eq:lattice-vertices} and the concavity of $u\mapsto u^{\alpha_n}$,
\begin{equation}\label{eq:sum-vertices}
 \sum_{j\in\mathbb F_r}|\operatorname{vert}(\conv(S_j(U)))|
 \leq A_n\sum_{j\in\mathbb F_r}|S_j(U)|^{\alpha_n}
 \leq A_n r^{1-\alpha_n}N^{\alpha_n},
\end{equation}
where an empty set contributes zero to the sum.

Fix $x\in S_k$ and choose a closed half-space $H_x$ containing $x$ with $|H_x\cap S|\leq k$. Observe that, for every $y\in (H_x\cap S)\setminus\{x\}$, we have $y-x\notin r\mathbb{Z}^n$. Indeed, otherwise the $r+1$ distinct points
$$x+\frac{i}{r}(y-x),\quad i=0,\ldots,r,$$
would belong to $H_x\cap S$, which is a contradiction. Thus the equation $$\langle U,y-x\rangle=0 \pmod{r}$$ has exactly $r^{n-1}$ solutions for $U$, and hence
$$\mathbb P\big(\langle U,y-x\rangle=0\pmod{r}\big)=\frac{1}{r}.$$
Set now $$j_x(U)=\langle U,x \rangle \pmod{r}.$$ It follows by the union bound that
$$\mathbb{P}\big(H_x \cap S_{j_x(U)}(U)=\{x\}\big)\geq 1-\frac{k-1}{r}\geq \frac{1}{2}.$$ On this event, $x$ is a vertex of the convex hull of $S_{j_x(U)}(U)$. Summing over $x\in S_k$ and using \eqref{eq:sum-vertices}, we obtain
\begin{align*}
 \frac{|S_k|}{2}&\leq \sum_{x \in S_k}\mathbb{P}\big(x \in \operatorname{vert}(\conv(S_{j_x(U)}(U)))\big) \leq \sum_{x \in S}\mathbb{P}\big(x \in \operatorname{vert}(\conv(S_{j_x(U)}(U)))\big) \\
 &= \mathbb{E}\left[\sum_{j\in\mathbb F_r}\big|\operatorname{vert}(\conv(S_j(U)))\big|\right]
 \leq A_n r^{1-\alpha_n}N^{\alpha_n}
 \leq A_n(4k)^{1-\alpha_n}N^{\alpha_n}.
\end{align*}
This proves \eqref{eq:shallow-lattice-points}. Finally, since $k\leq tN$ and $\nu(S_k)=|S_k|/{N}$, the desired estimate follows with $B_n=2\cdot 4^{\beta_n}A_n$.
\end{proof}

\begin{proof}[Proof of Theorem~$\ref{thm:depth-upper-bound}$]
For $n=1$, we have
$$q_\mu(x)=\min\{\mu(( -\infty,x]),\mu([x,+\infty))\}.$$
Each of the sets $\{x\in\mathbb{Z}:\mu((-\infty,x])\leq\varepsilon\}$ and $\{x\in\mathbb{Z}:\mu([x,+\infty))\leq\varepsilon\}$ has measure at most $\varepsilon$. Thus \eqref{eq:depth-main} holds with $D_1=2$.

Assume now that $n\geq 2$. We denote by $p$ the probability mass function of $\mu$. For every $s>0$, let
$$K_s=\{x\in\mathbb{Z}^n:p(x)\geq s\},\quad N(s)=|K_s|.$$ Since $p$ has a log-concave extension, $K_s$ is the intersection of a convex set with $\mathbb{Z}^n$, and since $\sum_{x\in\mathbb{Z}^n}p(x)=1$, we have $N(s)\leq 1/s$. Hence $K_s$ satisfies the assumptions of Lemma~\ref{lem:uniform-depth} whenever it is non-empty. In this case, denote by $\nu_s$ the uniform probability measure on $K_s$. For every closed half-space $H$ we have
$$\mu(H)\geq s|K_s\cap H|=sN(s)\nu_s(H),$$
so that $q_\mu(x)\geq sN(s)q_{\nu_s}(x)$ for every $x\in\mathbb{R}^n$. Fix $0<\varepsilon<1$ and write $E=\{x\in\mathbb{Z}^n:q_\mu(x)\leq\varepsilon\}$. Observe that if $N(s)>0$, then $$E \cap K_s \subseteq\left\{x\in K_s:q_{\nu_s}(x) \leq \frac{\varepsilon}{sN(s)}\right\}.$$ Therefore, by Lemma~\ref{lem:uniform-depth},
$$|E\cap K_s|\leq B_n N(s)\left(\frac{\varepsilon}{sN(s)}\right)^{\beta_n}=B_n\varepsilon^{\beta_n}s^{-\beta_n}N(s)^{\alpha_n}.$$
The same bound holds trivially if $N(s)=0$. Integrating with respect to $s$ and using Tonelli's theorem, we obtain
\begin{equation}\label{eq:depth-levelsets}
 \mu(E)=\int_0^\infty |E\cap K_s|\,ds
 \leq B_n\varepsilon^{\beta_n}\int_0^\infty s^{-\beta_n}N(s)^{\alpha_n}\,ds.
\end{equation}
We will show that the last integral is bounded by a constant depending only on $n$. Partition $\mathbb{Z}^n$ into the $2^n$ sets of the form $$m+2\mathbb{Z}^n, \quad m \in \{0,1\}^n.$$ For each such class $C$, set $N_C(s)=|K_s\cap C|$ and
$$M_C=\max_{x\in C}p(x).$$
Choose $z_C\in C$ with $p(z_C)=M_C$. Such a point exists since $p$ is summable. For every $x\in K_s\cap C$, the point $(x+z_C)/2$ belongs to $\mathbb{Z}^n$ and, by log-concavity,
$$p\left(\frac{x+z_C}{2}\right)\geq\sqrt{p(x)p(z_C)}\geq\sqrt{sM_C}.$$
Since the map $x\mapsto(x+z_C)/2$ is injective, we get
$$1\geq\sum_{x\in K_s\cap C}p\left(\frac{x+z_C}{2}\right)\geq N_C(s)\sqrt{sM_C}.$$
Moreover, $N_C(s)=0$ for $s>M_C$. Using the fact that $(u+v)^{\alpha_n}\leq u^{\alpha_n}+v^{\alpha_n}$ for $u,v\geq 0$, since $0<\alpha_n<1$, we obtain
\begin{align*}
 \int_0^\infty s^{-\beta_n}N(s)^{\alpha_n}\,ds
 &\leq \sum_{C:M_C>0}\int_0^{M_C}s^{-\beta_n}(sM_C)^{-\alpha_n/2}\,ds\\
 &=\sum_{C:M_C>0}\frac{2}{\alpha_n}
 \leq\frac{2^{n+1}}{\alpha_n}.
\end{align*}
Combining this with \eqref{eq:depth-levelsets} completes the proof.
\end{proof}

\begin{remark}\label{rem:constant-value}\rm
The dependence of the constant $D_n$ on the dimension can
be made explicit. Indeed, for $n \geq 2$ by \cite[Theorems~2, 4 and~5]{AGPSW},
one may take $A_n=(3n)^{5n}$ in \eqref{eq:lattice-vertices}.
Thus, the constant $B_n$ in Lemma~\ref{lem:uniform-depth}
satisfies
$$B_n=2\cdot 4^{\beta_n}A_n\leq \exp(C_1n\log n),$$
where $C_1>0$ is an absolute constant. Consequently, keeping track of the constants in the proof of
Theorem~\ref{thm:depth-upper-bound}, we obtain
$$D_n=\frac{2^{n+1}}{\alpha_n}B_n
\leq \exp(Cn\log n),$$
where $C>0$ is an absolute constant. For $n=1$, we may take $D_1=2$.
\end{remark}

\begin{remark}\label{rem:tukey-optimality}\rm
The exponent $\beta_n$ in Theorem~\ref{thm:depth-upper-bound} is optimal, uniformly over the class of discrete log-concave probability measures on $\mathbb{Z}^n$. Indeed, for $n=1$ and $m \geq 2$, let $\lambda_m$ be the uniform probability measure on $\{1,\ldots,m\}$. Then for $\varepsilon_m=1/m$ we have $$\lambda_m(\{x:q_{\lambda_m}(x) \leq\varepsilon_m\})=\lambda_m(\{1,m\})=2\varepsilon_m.$$ 
For $n \geq 2$ and $m \in \mathbb{N}$ consider the symmetric convex body 
$$K_m=\{(x,y): x \in [-m,m]^{n-1}, \,  \|x\|_2^2+|y| \leq nm^2\}$$
and set $S_m=K_m \cap \mathbb{Z}^n$. If $\mu_m$ is the uniform probability measure on $S_m$, then it is clearly discrete log-concave.
If $N_m=|S_m|$, we claim that $$N_m \approx_n m^{n+1}.$$ To see this, notice that if $(z,k) \in S_m$ there are $(2m+1)^{n-1}$ possible choices for $z$, and for each such $z$, there are between $2m^2+1$ and $2nm^2+1$ possible choices of $k$. 
For every $z \in [-m,m]^{n-1}\cap \mathbb{Z}^{n-1} $, consider the point $$x_z=(z,nm^2-\|z\|_2^2) \in S_m.$$ The closed half-space $$H_z=\big\{(x,y): y \geq nm^2+\|z\|_2^2-2\langle z,x \rangle\big\}$$ intersects $S_m$ only at $x_z$. Therefore, $$q_{\mu_m}(x_z)=\frac{1}{N_m}$$ and if we set $\varepsilon_m=1/N_m$, we obtain $$\mu_m(\{x:q_{\mu_m}(x) \leq \varepsilon_m\}) \geq \frac{(2m+1)^{n-1}}{N_m}\approx_n \varepsilon_m^{\beta_n},$$ which proves the optimality of the exponent $\beta_n$ for $n \geq 2$.
\end{remark}

\subsection{Cram\'er transform}
In this subsection we prove Theorem~\ref{thm:cramer-exponential}.

\begin{corollary}\label{cor:exponential-cramer-finite}
If $\mu$ is a discrete log-concave probability measure on $\mathbb{Z}^n$, then for every $0<t<1$ $$\mathbb{E}_\mu \big[e^{t\Lambda_\mu^\ast}\big]<+\infty.$$
In particular, $\Lambda_\mu^\ast$ has finite moments of all orders.
\end{corollary}

\begin{proof}
Let $p$ be the probability mass function of $\mu$. Following the proof of \cite[Theorem~2.1]{BP-discrete}, for $k\in\supp(p)$ and $\xi\in\mathbb{R}^n$ we have
$$\Lambda_\mu(\xi)\geq\langle\xi,k\rangle+\log p(k).$$
Taking the supremum in the definition of $\Lambda_\mu^\ast$ yields
$$0\leq\Lambda_\mu^\ast(k)\leq-\log p(k).$$
By Theorem~\ref{thm:extension-integrability}, there exist $A,B>0$ such that $p(k)\leq Ae^{-B\|k\|_2}$ for every $k\in\mathbb{Z}^n$. Hence for $0<t<1$,
\begin{align*}
\mathbb{E}_\mu \big[e^{t\Lambda_\mu^\ast}\big]
 &=\sum_{k\in\supp(p)}p(k)e^{t\Lambda_\mu^\ast(k)}\leq\sum_{k\in\supp(p)}p(k)^{1-t}\\
 &\leq A^{1-t}\sum_{k\in\mathbb{Z}^n}e^{-(1-t)B\|k\|_2}<+\infty.
\end{align*}
\end{proof}

This removes the integrability hypothesis from \cite[Theorem~2.1]{BP-discrete} and strengthens its conclusion to exponential integrability. The following example shows that the range of positive exponents is optimal.

\begin{remark}\label{rem:sharpness}\rm 
Fix $0<q<1$, and let $\mu$ have the geometric distribution on $\mathbb{Z}$ with $p(k)=(1-q)q^k$ for $k\geq0$ and $p(k)=0$ otherwise. Its logarithmic moment generating function is
$$\Lambda_\mu(\xi)=\log\left(\frac{1-q}{1-qe^\xi}\right),\quad\xi<-\log q,$$
and is $+\infty$ otherwise. For an integer $k\geq1$, the supremum defining $\Lambda_\mu^\ast(k)$ is attained at the unique point where $\Lambda_\mu'(\xi)=k$, that is, at $\xi=\log\left(\frac{k}{q(k+1)}\right)$. Substitution gives
$$\Lambda_\mu^\ast(k)=k\log\left(\frac{k}{q(k+1)}\right)-\log\bigl((1-q)(k+1)\bigr).$$
Consequently,
$$p(k)e^{\Lambda_\mu^\ast(k)}=\frac{1}{k+1}\left(\frac{k}{k+1}\right)^k\sim\frac{e^{-1}}{k},$$ 
as $k \to +\infty$. The harmonic series comparison yields $\mathbb{E}_\mu \big[e^{\Lambda_\mu^\ast}\big]=+\infty$. Since $\Lambda_\mu^\ast \geq 0$, the expectation is also infinite for every $t \geq 1$. This shows that the range $0<t<1$ in Corollary~\ref{cor:exponential-cramer-finite} cannot be enlarged, even in dimension one. In every higher dimension $n$, the same sharpness holds for the Cram\'er transform of $\mu\otimes\cdots\otimes\mu$ ($n$ times). This product measure is discrete log-concave and its Cram\'er transform is the sum of the coordinate Cram\'er transforms.
\end{remark}

However, Corollary~\ref{cor:exponential-cramer-finite} does not provide a uniform upper bound over the class of discrete log-concave probability measures on $\mathbb{Z}^n$.

\begin{corollary}\label{cor:uniform-exponential-cramer}
Let $n \geq 1$. There exists a constant $D_n \geq1$, depending only on $n$, such that for every discrete log-concave probability measure $\mu$ on $\mathbb{Z}^n$ and every $0<t<\beta_n$, $$\mathbb{E}_\mu \big[e^{t\Lambda^\ast_\mu}\big]\leq 1+\frac{D_nt}{\beta_n-t}.$$
\end{corollary}

\begin{proof}
Since $\Lambda_\mu^\ast \geq0$, for $0<t<\beta_n$ we obtain $$\mathbb{E}_\mu\big[ e^{t\Lambda_\mu^\ast}\big]=1+t\int_{0}^{+\infty}e^{tu}\mu(\{x:\Lambda_\mu^\ast(x) >u\})\, du.$$
Using the inequality $q_\mu \leq e^{-\Lambda^\ast_\mu}$ and Theorem~\ref{thm:depth-upper-bound} we get 
\begin{align*}
\int_{0}^{+\infty}e^{tu}\mu(\{x:\Lambda_\mu^\ast(x) >u\})\, du &\leq\int_{0}^{+\infty}e^{tu}\mu(\{x:q_\mu(x) <e^{-u}\})\, du\\
&\leq D_n\int_{0}^{+\infty}e^{-u(\beta_n-t)}\, du=\frac{D_n}{\beta_n-t}.
\end{align*} This concludes the proof.
\end{proof}

We next show that the range $0<t<\beta_n$ in Corollary~\ref{cor:uniform-exponential-cramer} is optimal.

\begin{proposition}
Let $n \geq 1$ and $t\geq \beta_n$. Then $$\sup_\mu \mathbb{E}_\mu \big[ e^{t\Lambda_\mu^\ast}\big]=+\infty,$$ where the supremum is taken over all discrete log-concave probability measures on $\mathbb{Z}^n$.
\end{proposition}

\begin{proof}
Since $\Lambda_\mu^\ast\geq 0$, it 
suffices to restrict ourselves to $t=\beta_n$.

For $n=1$ we have that $\beta_1=1$ and the calculation in Remark~\ref{rem:sharpness} yields the proof.

For $n \geq 2$ and every $m\in\mathbb N$, consider the set
$$S_m=\big\{(z,k)\in\mathbb Z^{n-1}\times\mathbb Z:
z\in[-m,m]^{n-1},\ \|z\|_2^2+|k|\leq nm^2\big\}$$ from Remark~\ref{rem:tukey-optimality}. Let $\mu_m$ be the uniform probability measure on $S_m$, which is discrete log-concave on $\mathbb{Z}^n$. Moreover, 
if $N_m=|S_m|$, we have $$N_m\approx_n m^{n+1}.$$
For every $z\in[-m,m]^{n-1}\cap\mathbb Z^{n-1}$ and every
$k\in\{1,\ldots,m^2\}$, consider the point
$$x_{z,k}=(z,nm^2-\|z\|_2^2-k)\in S_m.$$
By the definition of the Cram\'er transform, taking
$\xi=(2z,1)/k$, we obtain
\begin{align*}
e^{-\Lambda_{\mu_m}^\ast(x_{z,k})}&\leq \exp\big(\Lambda_{\mu_m}(\xi)-\langle \xi,x_{z,k}\rangle\big)\\
&=\frac{1}{N_m}\sum_{(y,s)\in S_m}e^{\langle \xi,(y,s)-x_{z,k}\rangle}.
\end{align*}
Writing $\ell=nm^2-\|y\|_2^2-s\geq 0$, we have that
$$\langle \xi,(y,s)-x_{z,k}\rangle=1-\frac{\|y-z\|_2^2+\ell}{k}.$$
For fixed $y$, the map from $s$ to $\ell$ is injective. Consequently,
\begin{align*}
e^{-\Lambda_{\mu_m}^\ast(x_{z,k})}
&\leq \frac{e}{N_m}
\sum_{y\in\mathbb Z^{n-1}}e^{-\|y-z\|_2^2/k}
\sum_{\ell=0}^{+\infty}e^{-\ell/k}\\
&\leq \frac{C_n}{N_m}k^{\frac{n+1}{2}},
\end{align*}
for some $C_n>0$, where we have used the estimates
$$\sum_{j\in\mathbb Z}e^{-j^2/k}\leq C\sqrt{k},\qquad
\sum_{\ell=0}^{\infty}e^{-\ell/k}\leq Ck,$$
which hold for every $k\geq 1$, with an absolute constant
$C>0$. Since $\beta_n=2/(n+1)$, it follows that
$$e^{\beta_n\Lambda_{\mu_m}^\ast(x_{z,k})}\geq c_n\frac{N_m^{\beta_n}}{k}.$$
Therefore,
\begin{align*}
\mathbb{E}_{\mu_m}\big[e^{\beta_n\Lambda_{\mu_m}^\ast}]
&\geq \frac{1}{N_m}\sum_{z\in[-m,m]^{n-1}\cap \mathbb{Z}^{n-1}}\,\sum_{k=1}^{m^2}e^{\beta_n\Lambda_{\mu_m}^\ast(x_{z,k})}\\
&\geq c_n N_m^{\beta_n-1}(2m+1)^{n-1}\sum_{k=1}^{m^2}\frac{1}{k}\\
&\geq \widetilde{c}_n\sum_{k=1}^{m^2}\frac{1}{k},
\end{align*}
where the last inequality follows from the fact that
$N_m\approx_n m^{n+1}$ and
$(n+1)(\beta_n-1)=-(n-1)$.

Letting $m\to+\infty$, concludes the proof.
\end{proof}

\section{Random polytopes}\label{sec:random-polytopes}
Let $\mu$ be a discrete log-concave probability measure on $\mathbb{Z}^n$,
and let $X_1,\ldots,X_N$ be independent random vectors with distribution $\mu$.
We set $P_N=\conv\{X_1,\ldots,X_N\}$ and denote by $f_0(P_N)$ the number
of vertices of $P_N$. As an application of
Theorem~\ref{thm:depth-upper-bound}, we establish sharp uniform estimates
for the expected missing measure and the expected number of vertices of $P_N$.

\begin{proposition}\label{prop:missing-measure}
    Let $n\geq1$. There exists a constant $A_n>0$, depending only on $n$, such that for every discrete log-concave probability measure $\mu$ on $\mathbb{Z}^n$ and for every $N\geq 1$, we have
$$\mathbb{E}\big[1-\mu(P_N)\big]\leq A_n N^{-\beta_n}.$$
\end{proposition}

\begin{proof}
If $N=1$, we have the trivial bound $$\mathbb{E}\big[1-\mu(P_N)\big] \leq 1.$$ So we may assume that $N \geq 2$. For $u>0$, set $$\Phi_\mu(u)=\int_{\mathbb{R}^n}e^{-u q_\mu(x)}\,d\mu(x).$$
By Tonelli's theorem and Theorem~\ref{thm:depth-upper-bound}, we have
\begin{align}\label{eq:discrete-phi-bound}
\Phi_\mu(u)
&=u\int_0^\infty e^{-us}\mu(\{x:q_\mu(x) \leq s\})\,ds\notag\\
&\leq D_nu\int_0^\infty e^{-us}s^{\beta_n}\,ds
=D_n\Gamma(1+\beta_n)u^{-\beta_n},
\end{align}
where we have used the fact that $\mu(\{x:q_\mu(x)\leq s\})=1$ for $s\geq1$ and $D_n\geq1$.
On the other hand, \cite[Theorem~3.5, (3.8)]{Pafis-random}
yields
$$\mathbb{E}\big[1-\mu(P_N)\big]\leq 2\Phi_\mu(\kappa_n N),$$
where $\kappa_n=(\log 2)/(4n)$. Combining this with
\eqref{eq:discrete-phi-bound}, we obtain the upper bound.
\end{proof}

\begin{proposition}\label{prop:vertices}
    Let $n\geq1$. There exists a constant $B_n>0$, depending only on $n$, such that for every discrete log-concave probability measure $\mu$ on $\mathbb{Z}^n$ and for every $N\geq1$, we have
$$\mathbb{E}[f_0(P_N)]\leq B_n N^{1-\beta_n}.$$
\end{proposition}

\begin{proof}
If $n=1$, then $f_0(P_N) \leq 2$. So we may assume that $n \geq 2$. Set $P_0=\emptyset$ and
observe that every vertex of $P_N$, when it first appears in the sample,
lies outside the convex hull of the preceding points. Therefore,
$$f_0(P_N)\leq\sum_{j=1}^N\mathbf{1}_{\{X_j\notin P_{j-1}\}}.$$
Taking expectations and using the independence of $X_j$ and $P_{j-1}$,
we obtain
\begin{equation}\label{eq:vertex-missing}
\mathbb{E} \big[f_0(P_N)\big]\leq\sum_{j=1}^N\mathbb{P}(X_j\notin P_{j-1})
=\sum_{j=0}^{N-1}\mathbb{E} \big[1-\mu(P_j)\big].
\end{equation}
The upper bound in Proposition~\ref{prop:missing-measure} yields
\begin{align*}
\mathbb{E}\big[f_0(P_N)\big]
&\leq 1+A_n\sum_{j=1}^{N-1}j^{-\beta_n}\\
&\leq 1+A_n\int_0^N s^{-\beta_n}\,ds
\leq B_n N^{1-\beta_n},
\end{align*}
where we used that $\beta_n<1$. This completes the proof.
\end{proof}

\begin{remark}\rm
We claim that the exponents of $N$ in Proposition~\ref{prop:missing-measure} and Proposition~\ref{prop:vertices} are sharp.

Let $n=1$. Since $1 \leq f_0(P_N) \leq 2$ for every $N \geq 1$, we have nothing to prove for the number of vertices. For the missing measure, let $\lambda_m$ be the uniform probability measure on $\{1,\ldots,m\}$ for every $m \geq 2$. Observe that for $N \geq 1$ 
$$\mathbb{E}\big[1-\lambda_m(P_N)\big]=\frac{1}{m}\sum_{j=1}^m\mathbb{P}(j \notin P_N)=\frac{2}{m}\sum_{j=1}^{m-1}\left(\frac{j}{m}\right)^N.$$ Letting $m \to +\infty$, the Riemann sum converges to $$2\int_{0}^1 t^N\,dt=\frac{2}{N+1} \geq \frac{1}{N}.$$ This yields the sharpness, as $\beta_1=1$.

Let $n \geq 2$. For $m \geq 1$ we consider the
uniform probability measure $\mu_m$ on $$S_m=\big\{(z,k)\in\mathbb Z^{n-1}\times\mathbb Z:
z\in[-m,m]^{n-1},\ \|z\|_2^2+|k|\leq nm^2\big\}$$ introduced in Remark~\ref{rem:tukey-optimality}. The argument there implies that if $N_m=|S_m|$, then $N_m \approx_n m^{n+1}$ and more precisely, $$N_m \geq(2m+1)^{n-1}(2m^2+1)>m^{n+1}.$$ For every $z \in [-m,m]^{n-1}\cap \mathbb{Z}^{n-1} $ we have defined $$x_z=(z,nm^2-\|z\|_2^2) \in S_m,$$ which is an  exposed point of $\conv(S_m)$. Hence, it belongs to $P_N$
if and only if it occurs in the sample. In this case it is also a
vertex of $P_N$. Consequently,
\begin{align*}
&\mathbb{E}\big[1-\mu_m(P_N)\big]
\geq \frac{(2m+1)^{n-1}}{N_m}\left(1-\frac1{N_m}\right)^N,\\
&\mathbb{E} \big[f_0(P_N)\big]
\geq (2m+1)^{n-1}\big[1-\left(1-\frac1{N_m}\right)^N\big].
\end{align*}
Choose $m=\lceil N^{1/(n+1)}\rceil$. Therefore, $N\leq N_m\leq C_nN$
and $m\approx_n N^{1/(n+1)}$. Using the inequality $$e^{-2y}\leq 1-y\leq e^{-y}, \quad 0 \leq y \leq 1/2,$$  we obtain
$$\left(1-\frac1{N_m}\right)^N\geq e^{-2N/N_m}\geq e^{-2},\qquad
1-\left(1-\frac1{N_m}\right)^N\geq 1-e^{-N/N_m}\geq 1-e^{-1/C_n}.$$
It follows that
$$\mathbb E\big[1-\mu_m(P_N)\big]\geq c_n  N^{-\beta_n}$$
and
$$\mathbb{E} \big[ f_0(P_N)\big]\geq \widetilde{c}_n N^{1-\beta_n}.$$
This proves the claim. 
\end{remark}
\bigskip

\noindent {\bf Acknowledgements.} I would like to thank A.~Giannopoulos for his helpful suggestions.

\bigskip

\noindent\textbf{AI Declaration.} The author acknowledges the assistance of ChatGPT (GPT-6, OpenAI) at the final stage of the preparation of this work. This included proof checking, corrections and suggestions on the presentation.  The author takes full responsibility for the content and correctness of the manuscript.

\bigskip 

\medskip

\noindent\textbf{2020 Mathematics Subject Classification.} Primary 60D05, 52A41; Secondary 60E15, 52A22, 52C07, 52B20.

\smallskip 

\noindent\textbf{Keywords.} Discrete log-concavity, convex extensibility, half-space depth, wet part, Cram\'er transform, random polytopes.

\bigskip

\medskip

\noindent \textsc{Minas \ Pafis}: Department of Mathematics, National and Kapodistrian University of Athens, Panepistimioupolis 157-84,
Athens, Greece.

\smallskip

\noindent \textit{E-mail:} \texttt{mipafis@math.uoa.gr}

\end{document}